\documentclass[11pt]{amsart}
\usepackage[a4paper,margin=2.5cm]{geometry}
\usepackage{amsmath,amssymb,amsthm}
\usepackage[colorlinks=true,allcolors=blue]{hyperref}
\newtheorem{theorem}{Theorem}
\newtheorem{lemma}[theorem]{Lemma}
\newtheorem{proposition}[theorem]{Proposition}
\newtheorem{corollary}[theorem]{Corollary}
\theoremstyle{remark}
\newtheorem{remark}[theorem]{Remark}
\newcommand{\R}{\mathbb R}\newcommand{\C}{\mathbb C}\newcommand{\F}{\mathbb F_2}
\newcommand{\CP}{\mathbb{CP}}\newcommand{\LL}{\mathbb L}\newcommand{\D}{\mathcal D}
\newcommand{\Herm}{\operatorname{Herm}}\newcommand{\B}{\mathcal B}
\title[A real II$_1$ AW$^*$-factor which is not a real W$^*$-algebra]{A real AW$^*$-factor of type II$_1$\\ which is not a real W$^*$-algebra}
\author{Abdugafur A. Rakhimov}
\address{Department of Algebra and Functional Analysis, National University of Uzbekistan named after M.~Ulugbek,
Tashkent, Uzbekistan}
\address{Department of Mathematics, Faculty of Science, Karadeniz Technical University, Trabzon, Turkey}
\email{rakhimov@ktu.edu.tr}
\urladdr{https://orcid.org/0000-0002-2675-1510}
\author{Nilufarkhon V. Rakhmonova}
\address{Department of Digital Technologies and Mathematics, Kokand University, Turkistan Street 28A,
Kokand 150700, Fergana Region, Uzbekistan}
\email{n.rahmonova@kokanduni.uz}
\urladdr{https://orcid.org/0009-0005-5393-0046}

\begin{document}
\begin{abstract}
We construct a real AW$^*$-factor $M$ of type II$_1$ which is not a real W$^*$-algebra; its
complexification $M+iM$ is an AW$^*$-factor of type II$_1$. The construction starts from the recent examples of
C$^*$-algebras that have quasitraces but no traces, presented by Blackadar and R{\o}rdam. We enlarge such an
algebra by unitaries which implement a conjugation on a dense set of self-adjoint elements, up to block diagonal approximation, so that every quasitrace becomes invariant under the conjugation. The Euler class obstruction of Blackadar and R{\o}rdam survives modulo $2$, because
passing to the space of real structures that commute with a given self-adjoint bundle endomorphism is injective on cohomology with
$\mathbb Z/2$ coefficients.
\end{abstract}
\maketitle

\section{Introduction}

A real AW$^*$-factor is a real AW$^*$-algebra whose center is $\R1$ \cite[Section 4.2]{AR}. This paper is about the following question:
is there a real AW$^*$-factor of type II$_1$ which is not a real W$^*$-algebra?

In the complex case this is Kaplansky's problem, which is equivalent to the question whether all $2$-quasitraces on
C$^*$-algebras are traces \cite{BH,Hq}. The answer is negative: a C$^*$-algebra with quasitraces but no
traces was found by Blackadar and R{\o}rdam \cite{BRq} gave a presentation of the proof with improved
constants. In the real case, real AW$^*$-factors which are not W$^*$-algebras are known in type III
\cite[Proposition 4.3.4 and Corollary 4.7.6]{AR}. A finite real AW$^*$-algebra which is not a W$^*$-algebra is given in
\cite[Corollary 7.3]{AH}; it is a complex II$_1$ AW$^*$-factor regarded as a real algebra, so its center is $\C$ and it is not a
real AW$^*$-factor. We prove the following.

\begin{theorem}[Corollary~\ref{QB}]\label{intro}
There is a real AW$^*$-factor $M$ of type II$_1$ which is not a real W$^*$-algebra. Moreover, $M+iM$ is an
AW$^*$-factor of type II$_1$.
\end{theorem}

The proof uses \cite[Proposition 4.7]{BRq} (the vector bundles, the maps between them and the
dimension count), so Theorem~\ref{intro} depends on the preprint \cite{BRq}.

\emph{The idea.} If a conjugation $\Gamma$ of a C$^*$-algebra $A$ fixes an extreme quasitrace $\sigma$ that is not a trace, then $\Gamma$ extends to
the AW$^*$-completion $N$ of $A$ with respect to $\sigma$, and the fixed points form the required $M$. The difficulty is to have
$\sigma$ extreme and invariant at the same time. For the universal algebra of \cite{BRq} the natural conjugation does move some extreme
quasitraces (Proposition~\ref{neg}). We therefore enlarge the algebra by unitaries $u$ with $ubu^*=\Gamma(b)$ until every
quasitrace is invariant, without destroying the obstruction of \cite{BRq}. The obstruction is the top Chern class of a vector bundle; it survives
\emph{modulo $2$}, because $c_k(\bar E)=(-1)^kc_k(E)\equiv c_k(E)$ and because of Lemma~\ref{top}, the main topological step.

\medskip
\noindent\textbf{Conventions.} Quasitrace means $2$-quasitrace; $QT(A)$ is the set of normalized ones. $\Gamma$ always denotes
a conjugate linear $*$-automorphism of period $2$; with $\alpha(a)=\Gamma(a)^*$ the real form is
$A^\Gamma=\{a:\Gamma(a)=a\}=\{a:\alpha(a)=a^*\}$. For $a=a^*$ we have $(\sigma\circ\alpha)(a)=\sigma(\Gamma(a))$. For
$\sigma\in QT(A)$ and $a,b$ self-adjoint, $|\sigma(a)-\sigma(b)|\le\|a-b\|$ (monotonicity, since $1$ is central). Cohomology is
\v{C}ech cohomology with coefficients $\F=\mathbb Z/2$.

\section{$\Gamma$ acts nontrivially on $QT(\B(8,\delta))$}

Let $\frac12<\delta<1$ and let $\B=\B(8,\delta)$ be the universal unital C$^*$-algebra generated by $x_1,\dots,x_8$ with the relations
$\sum_jx_j^*x_j=1$ and $\sum_jx_jx_j^*\le\delta$ \cite{BRq}. By universality there is a conjugation $\Gamma$ of $\B$ with $\Gamma(x_j)=x_j$ for all $j$.

\begin{proposition}\label{neg}
There is $\sigma\in QT(\B)$ with $\sigma\circ\Gamma\ne\sigma$ on $\B_h$. Hence $QT(\B)$ has an extreme point that is not
$\Gamma$-invariant.
\end{proposition}
\begin{proof}
By \cite[Corollary 5.2]{BRq} there are a II$_1$ AW$^*$-factor $N$, with faithful quasitrace $\tau$, and $y_1,\dots,y_8\in N$
satisfying the relations of $\B$; say $y_1\ne0$. As $N$ is finite, $y_1=w|y_1|$ with $w$ unitary (AW$^*$-algebras have polar decomposition, see \cite{Be}, and $N$ is finite). The elements
$y_j'=i\,w^*y_j$ satisfy the same relations: $\sum y_j'^*y_j'=1$, $\sum y_j'y_j'^*=w^*(\sum y_jy_j^*)w\le\delta$. Let
$\varphi\colon\B\to N$, $\varphi(x_j)=y_j'$, $\sigma=\tau\circ\varphi$ and $h=\frac1{2i}(x_1-x_1^*)$. Then
$\varphi(h)=|y_1|$, so $\sigma(h)=\tau(|y_1|)>0$, while $\Gamma(h)=-h$ gives $\sigma(\Gamma(h))<0$. If all extreme points were
invariant, then so would be all of $QT(\B)$ by Krein--Milman, as $\sigma\mapsto\sigma\circ\Gamma$ is affine and continuous.
\end{proof}

\section{The topological lemma}

\begin{lemma}\label{top}
Let $Z$ be a compact Hausdorff space, $W\to Z$ a hermitian complex vector bundle of rank $r$ and $b$ a continuous self-adjoint
endomorphism of $W$. Put
\[
Z'=\{(z,c): z\in Z,\ c\colon W_z\to W_z \text{ antiunitary},\ c^2=1,\ c\,b_z=b_z\,c\},\qquad f(z,c)=z .
\]
Then $Z'$ is compact, $f$ is onto, and $f^*\colon H^*(Z)\to H^*(Z')$ is injective.
\end{lemma}
\begin{proof}
Compactness is clear; $f$ is onto, since complex conjugation in an orthonormal eigenbasis of $b_z$ is a point of the fiber.

\emph{Universal situation.} Let $G$ be a complex Grassmannian with tautological rank $r$ bundle $W_0$ such that $W=g^*W_0$
(as hermitian bundles) for some $g\colon Z\to G$: if $\iota$ is an injective bundle map of $W$ into a trivial hermitian bundle, replace it by the isometric one
$\iota(\iota^*\iota)^{-1/2}$. Let $E=\Herm(W_0)$, a manifold fibered over $G$. Then $(W,b)$ is the pullback of the
tautological pair over $E$ by a map $\beta\colon Z\to E$. Let $T\to E$ be the corresponding space of pairs $(b,c)$, $cb=bc$,
and $p\colon T\to E$ the projection; so $Z'=Z\times_ET$. Over a point of $G$, the set of all $c$ is
$U(r)/O(r)$ (real structures on $\C^r$), a compact manifold of dimension $\frac{r(r+1)}2$, and for given $c$ the set of $b$ is the linear
space of symmetric operators of the real space $\operatorname{Fix}(c)$, of dimension $\frac{r(r+1)}2$. The latter is the range of the projection $b\mapsto\frac12(b+cbc)$ of $\Herm(\C^r)$, which has constant rank
and depends smoothly on $c$. So $T$ is a manifold (a vector bundle
over a bundle of homogeneous spaces), a closed embedded submanifold of $E\times_GV$ (a smooth subbundle of the product of $\Herm(\C^r)$ with the compact submanifold of all $c$), where $V$ is the real vector bundle of antilinear endomorphisms of
$W_0$, and $\dim T_z=r^2+r$ for the part $T_z$ of $T$ over a point of $G$.

\emph{A universal class.} Let $DV$, $SV$ be the disc and sphere bundles of $V$ of radius $2\sqrt r$ (Hilbert--Schmidt norm) pulled back to $E$; every $c$
as above has norm $\sqrt r$, so $T$ lies in the interior of $DV$. Let $U\supset T$ be an open tubular neighborhood whose closure $\bar U$ is a closed disc bundle in the interior of $DV$, with projection
$\pi\colon\bar U\to T$, $\nu\in H^{N-r}(\bar U,\partial U)$ the Thom class of the normal bundle of $T$, $N=\operatorname{rank}_\R V=2r^2$ (the codimension of
$T$ is $r^2+2r^2-(r^2+r)=N-r$), $F\to T$ the real rank $r$ bundle with fiber $\operatorname{Fix}(c)$, and
\[
\mu=\nu\cdot\pi^*w_r(F)\in H^N(\bar U,\partial U)\cong H^N(DV,DV\setminus U)
\]
(excision); this is the Gysin image of $w_r(F)$ under the embedding $T\subset DV$.
All tubes used below are shrinkings of one fixed tube, with the same projection $\pi$; they can be chosen inside any given neighborhood of $T$, and the classes $\mu$ correspond to each other under
the restriction isomorphisms. We claim that the image of $\mu$ in $H^N(DV,SV)\cong H^0(E)=\F$ (Thom isomorphism;
$E$ is connected) is the Thom class $t_V$ of $V$.

It suffices to check this over one point of $E$: take $W_z=\C^r$ and $b=\operatorname{diag}(\lambda_1,\dots,\lambda_r)$ with distinct $\lambda_i$. There $p$ is a submersion at
all points of the fiber $p^{-1}(b)$: if $c$ is in this fiber, then after a diagonal unitary change of basis $c$ is the standard conjugation; moving $b$ with $c$ fixed gives all real symmetric matrices, and
moving $(b,c)$ by the one-parameter group of $X=iS$, $S$ real symmetric, gives $[X,b]=\big(is_{jk}(\lambda_k-\lambda_j)\big)$, i.e.\ all imaginary hermitian
matrices. Hence $T$ is transversal to the fiber $V_b$, and $\nu$ restricts to the Thom class of the normal bundle of $p^{-1}(b)$ in $V_b$ (naturality of Thom classes under transversal pullback).
As for the factor $\pi^*w_r(F)$: put $P=p^{-1}(b)$. Since $p$ is proper and a submersion along $P$, there are a contractible neighborhood $B$ of $b$ and a diffeomorphism $p^{-1}(B)\cong B\times P$ over $B$; let
$\rho\colon p^{-1}(B)\to P$ be the projection, so $F|_{p^{-1}(B)}\cong\rho^*(F|_P)$. If the tube is small, $\pi$ maps $\bar U\cap V_b$ into $p^{-1}(B)$, and $\rho\circ\pi$ is the identity on $P$. Hence on a small tube of $P$ in
$V_b$ it is homotopic to the tube projection $\pi_b$, and $\pi^*w_r(F)$ restricts to $\pi_b^*w_r(F|_P)$. The
elements of $p^{-1}(b)$ are $c(v)=d\bar v$, $d=\operatorname{diag}(d_1,\dots,d_r)$, $|d_i|=1$; so $p^{-1}(b)=(S^1)^r$ and
$\operatorname{Fix}(c)=\bigoplus_i\sqrt{d_i}\,\R e_i$. Thus $F|_{p^{-1}(b)}$ is the sum of the M\"obius bundles of the $r$ coordinate circles and $w_r(F)=t_1\cdots t_r$, the generator of
$H^r((S^1)^r)$. The product of this generator with the Thom class of the normal bundle is the Gysin image $i_!(w_r(F|_P))$ under $i\colon P\to DV_b$, and
$\langle i_!(w_r(F|_P)),[DV_b,SV_b]\rangle=\langle t_1\cdots t_r,[P]\rangle=1$. So $\mu$ restricts to the generator of $H^N(DV_b,SV_b)$, as claimed.

\emph{Injectivity.} Pull back everything by $\beta$; $DV_Z$, $SV_Z$ denote the pullbacks to $Z$, $q\colon DV_Z\to Z$ the projection, $Z'\subset DV_Z$ compact,
$q|_{Z'}=f$. Let $x\in H^j(Z)$ with $f^*(x)=0$. By continuity of \v{C}ech cohomology there is a closed neighborhood $K$ of $Z'$ in $DV_Z$ with
$q^*(x)|_K=0$, so $q^*(x)$ is the image of some $\tilde x\in H^j(DV_Z,K)$. Let $\hat\beta\colon DV_Z\to DV$ be the canonical map, so $Z'=\hat\beta^{-1}(T)$. The set $\hat\beta(DV_Z\setminus\operatorname{int}K)$ is compact and disjoint from $T$; choose $U$ disjoint from it. Then the preimage
$U_Z$ of $U$ in $DV_Z$ is contained in $K$. Let $\mu_Z\in H^N(DV_Z,DV_Z\setminus U_Z)$ be the pullback of $\mu$. Then
\[
\tilde x\cdot\mu_Z\in H^{j+N}\big(DV_Z,\;K\cup(DV_Z\setminus U_Z)\big)=H^{j+N}(DV_Z,DV_Z)=0 .
\]
(The relative cup product $H^*(X,A)\otimes H^*(X,B)\to H^*(X,A\cup B)$ is defined in \v{C}ech (= Alexander--Spanier) cohomology for closed subsets $A,B$ of a compact
Hausdorff space $X$; on the manifolds above \v{C}ech and singular cohomology agree.) Its image in $H^{j+N}(DV_Z,SV_Z)$ is $q^*(x)\cdot t_V$ by the claim and naturality of the Thom class. So $q^*(x)\cdot t_V=0$, and $x=0$ by the Thom isomorphism.
\end{proof}

\begin{remark}
For $r=1$, $Z'$ is the circle bundle of $W^{\otimes2}$ and the lemma is the Gysin sequence with $c_1(W^{\otimes 2})=2c_1(W)=0$
mod $2$. For $b=0$, it says that $H^*(BU(r))\to H^*(BO(r))$, $c_k\mapsto w_k^2$, remains injective after pullback. With integral coefficients
the lemma is false.
\end{remark}

\begin{corollary}\label{topinf}
Let $(W_\beta,b_\beta)$, $\beta\in I$, be countably many pairs over $Z$ as in Lemma~\ref{top}, and let $\hat Z$ be the fiber product over $Z$ of all
$Z'_\beta$. Then $\hat Z$ is compact, $\hat Z\to Z$ is onto, and $H^*(Z)\to H^*(\hat Z)$ is injective.
\end{corollary}
\begin{proof}
For finite $I$ apply Lemma~\ref{top} successively to the pulled back pairs. In general
$H^*(\hat Z)=\varinjlim H^*(\text{finite fiber products})$ by continuity of \v{C}ech cohomology.
\end{proof}

\section{Test algebras with a real structure}

Fix $n=8$, $\frac12<\delta<1$. For $m,R\ge1$ let $Y=Y_{m,R}=\prod_{i=1}^R\CP^{k_i}$ and $E_j$ $(j\ge0)$ be the space and the bundles of
\cite[Proposition 4.7]{BRq} (restated there as Proposition 2.3) and let $x_i^j\colon E_j\to E_{j+1}$ be the maps with $\sum_i(x_i^j)^*x_i^j=1$,
$\sum_ix_i^j(x_i^j)^*\le\delta$. Put
\[
P_j=E_j\oplus\bar E_j,\qquad J(v,\bar w)=(w,\bar v),\qquad X_i^j=x_i^j\oplus\overline{x_i^j}.
\]
$J$ is a continuous antiunitary involution on each $P_j$ and $X_i^jJ=JX_i^j$.

Let $\theta=(\theta_{m,R}\colon Z_{m,R}\to Y_{m,R})$ be a family of surjections from compact Hausdorff spaces such that all $\theta_{m,R}^*$ are injective on
$H^*(\,\cdot\,;\F)$ (Chern classes over $Z_{m,R}$ are defined by classifying maps); call $Z=(Z_{m,R})$ \emph{admissible}. Let $\D(Z)$ be the algebra $\D$ of \cite[proof of Theorem 2.1]{BRq} for the pulled back
bundles $P_j$: the norm closure of the bounded families of adjointable operators $y=(y_{jk})$, $y_{jk}\colon P_k\to P_j$ over $Z_{m,R}$,
strictly continuous and with $y_{jk}=0$ for $|j-k|>S$, $S$ independent of $(m,R)$ (``propagation $\le S$''). Put $\Gamma(y)=JyJ$. Then $\Gamma$ is a
conjugate linear involutive $*$-automorphism preserving propagation, $\Gamma(P_j)=P_j$, and $X_i=\sum_jX_i^j\in\D(Z)$ satisfy
\begin{equation}\label{hyp}
\Gamma(X_i)=X_i,\qquad \textstyle\sum_iX_i^*X_i=1,\qquad \sum_iX_iX_i^*\le\delta .
\end{equation}

\begin{proposition}\label{obstr}
If $Z$ is admissible, then no $M_m(\D(Z))$ is properly infinite.
\end{proposition}
\begin{proof}
As in \cite[proof of Theorem 2.1]{BRq}: if $M_m(\D(Z))$ is properly infinite, then for some $R$, in all coordinates (the implementing partial isometries $v=v(P_0\otimes1)$ live in the finite rank corners, i.e.\ in matrices over $C(Z_{m,R})\otimes\mathcal K$),
$P_0\otimes1_{2m}\precsim\bigoplus_{j=0}^RP_j\otimes1_m$. Use the coordinate $(m',R)$ with $m'=2m$. By \cite[Proposition 4.7]{BRq} (with $m'$), $E_j=\bigoplus_{i=0}^j\LL_i\otimes1_{\alpha_{i,j}}$ with
$\LL_0$ trivial and $k_i=m'\sum_{j=i}^R\alpha_{i,j}$. The right side is $\Theta\oplus V$ with $\Theta$ trivial of rank
$2m\sum_{j}\alpha_{0,j}=m'\sum_{j=0}^R\alpha_{0,j}=40m'^2(2^{R+1}-1)$ and
\[
V=\bigoplus_{i=1}^R(\LL_i\oplus\bar\LL_i)\otimes1_{k_i/2},\qquad c_{\rm top}(V)\equiv\prod_{i=1}^Rx_i^{k_i}\not\equiv0\ \text{ in }H^*(Y_{m',R};\F).
\]
The left side is trivial of rank $2m\cdot2d_0=2m'd_0=40m'^2\,2^{R+1}>\operatorname{rank}\Theta$. By admissibility $c_{\rm top}(V)\ne0$ in
$H^*(Z_{m',R};\F)$. But if a trivial bundle $\Theta_1$ with $\operatorname{rank}\Theta_1>\operatorname{rank}\Theta$ embeds in $\Theta\oplus V$, with
complement $G$, then $c(V)=c(G)$ and $\operatorname{rank}G<\operatorname{rank}V$, so $c_{\rm top}(V)=0$, a contradiction.
\end{proof}

\section{Reduction to block diagonal elements}

Let $C\subset\mathbb N$. A \emph{cut} $c\in C$ separates $\{j<c\}$ from $\{j\ge c\}$; an entry $(j,k)$ \emph{crosses} $c$ if $j$ and $k$ are separated by $c$. A bounded,
strictly continuous family $y=(y_{jk})$ is \emph{$C$-block diagonal} if no nonzero entry crosses a cut. If the gaps of $C$ are bounded (uniformly in $(m,R)$, the initial interval included, and $C$ is infinite), such families have finite propagation, so they lie in $\D(Z)$.

\begin{lemma}\label{cut}
Let $a'=a'^*\in\D(Z)$ have propagation $\le S$ and let $\varepsilon>0$. There are self-adjoint block diagonal $a_0,a_1,e\in\D(Z)$ (with bounded gaps)
such that for every unital $\Gamma$-invariant C$^*$-subalgebra $A$ of $\D(Z')$, $Z'$ over $Z$, containing (the pullbacks of) $a'$, $a_0,a_1,e$ and the diagonal
operators $g_0,g_1$ below, and all $\sigma\in QT(A)$,
\[
|\sigma(a')+\sigma(e)-\sigma(a_0)-\sigma(a_1)|\le\varepsilon,\qquad
|\sigma(\Gamma a')+\sigma(\Gamma e)-\sigma(\Gamma a_0)-\sigma(\Gamma a_1)|\le\varepsilon .
\]
\end{lemma}
\begin{proof}
Let $L\ge8S$ be large, $C_0=2L\mathbb N$, $C_1=2L\mathbb N+L$. Choose a function $\vartheta\colon\mathbb N\to[0,\frac\pi2]$ with Lipschitz constant $\le2\pi/L$ such that
$g_0=\cos\vartheta$ vanishes at distance $\le S$ from $C_0$ and $g_1=\sin\vartheta$ vanishes at distance $\le S$ from $C_1$; this is possible since $\vartheta$ has to pass from $0$ to $\frac\pi2$ on intervals of length $L-2S\ge\frac34L$; regard $g_0,g_1$ as
diagonal operators ($\Gamma(g_i)=g_i$). Then $\kappa:=\max_i\|[g_i,a']\|\le(2S+1)\,2\pi S\|a'\|/L$. Let $a_i$ be obtained from $a'$ by deleting the entries that cross a
cut of $C_i$. A deleted entry $(j,k)$ has $j,k$ at distance $\le S$ from $C_i$, so $g_ia_i=g_ia'$, $a_ig_i=a'g_i$. With the unitary
$w=\left(\begin{smallmatrix}g_0&g_1\\g_1&-g_0\end{smallmatrix}\right)$,
\[
w^*\begin{pmatrix}a_0&0\\0&a_1\end{pmatrix}w=
\begin{pmatrix}g_0a'g_0+g_1a'g_1& g_0a'g_1-g_1a'g_0\\ \ast& e\end{pmatrix},\qquad e=g_1a_0g_1+g_0a_1g_0 .
\]
The $(1,1)$ entry is within $2\kappa$ of $a'$ and the off-diagonal ones have norm $\le2\kappa$. Moreover $e$ is
$(C_0\cup C_1)$-block diagonal: $a_0$ has no entries across $C_0$, and $g_0a_1g_0$ has none since $g_0=0$ near $C_0$; similarly for $C_1$.
For the extension $\sigma_2$ of $\sigma$ to $M_2(A)$, $\sigma_2(x\oplus y)=\sigma(x)+\sigma(y)$ and $|\sigma_2(h)-\sigma_2(k)|\le2\|h-k\|$, so
the first expression is at most $8\kappa\le\varepsilon$ for large $L$. The second follows by applying $\Gamma$ to all elements.
\end{proof}

\begin{lemma}\label{conj}
Let $b=b^*\in\D(Z)$ be block diagonal with bounded gaps, $Z$ admissible. There is an admissible $Z'$ over $Z$ and a unitary $u\in\D(Z')$ with $ubu^*=\Gamma(b)$ in
$\D(Z')$. For countably many $b$'s one $Z'$ can be chosen for all of them.
\end{lemma}
\begin{proof}
In each coordinate $(m,R)$ and for each block $\beta$, $W_\beta=\bigoplus_{j\in\beta}P_j$ is a vector bundle of finite rank over $Z_{m,R}$ and
$b$ restricts to a self-adjoint endomorphism $b_\beta$. Let $Z'_{m,R}$ be the fiber product of Corollary~\ref{topinf} for all $\beta$ (and all $b$'s); $Z'$ is
admissible. Over $Z'_{m,R}$ there is the tautological antiunitary involution $c_\beta$ of $W_\beta$ with $c_\beta b_\beta=b_\beta c_\beta$. Put
$u_\beta=J\circ c_\beta$, a (complex linear) unitary depending continuously on the point ($b_\beta$ is norm continuous, being a finite matrix of bundle maps), and
$u=\bigoplus_\beta u_\beta$. It is strictly continuous, since it is bounded and each of its finitely supported corners is norm continuous, and it has finite propagation; so $u\in\D(Z')$. Then
$ubu^*=J\,c\,b\,c\,J=JbJ=\Gamma(b)$.
\end{proof}

\section{The main construction}

\begin{theorem}\label{main}
There is a separable unital C$^*$-algebra $A$ with a conjugate linear involutive $*$-automorphism $\Gamma$ such that $QT(A)\ne\emptyset$, $A$ has no
tracial state, and $\sigma\circ\Gamma=\sigma$ on $A_h$ for \emph{every} $\sigma\in QT(A)$.
\end{theorem}
\begin{proof}
Let $Z^0=(Y_{m,R})$ and let $A_0\subset\D(Z^0)$ be the unital C$^*$-algebra generated by $X_1,\dots,X_8$. Suppose $Z^s$ is admissible and $A_s\subset\D(Z^s)$ is separable, unital and
$\Gamma$-invariant. Choose a countable dense set $\{a_k\}\subset(A_s)_h$; for all $k,l$ choose $a'_{k,l}=a'^*_{k,l}\in\D(Z^s)$ of finite propagation with
$\|a_k-a'_{k,l}\|\le1/l$, and the elements $a_0,a_1,e,g_0,g_1$ of Lemma~\ref{cut} for $a'_{k,l}$ and $\varepsilon=1/l$. Apply Lemma~\ref{conj} to all these (countably many) block
diagonal $a_0,a_1,e$; this gives $Z^{s+1}$ and unitaries $u$. Let $A_{s+1}\subset\D(Z^{s+1})$ be the C$^*$-algebra generated by the pullbacks of $A_s$ and of all the
elements above, the unitaries $u$, and the images of all these under $\Gamma$. The pullbacks give unital $\Gamma$-equivariant embeddings $A_s\to A_{s+1}$.
Let $A=\varinjlim A_s$, with the induced $\Gamma$.

\emph{Quasitraces exist.} By Proposition~\ref{obstr} no matrix algebra over $\D(Z^s)$, hence none over its unital subalgebra $A_s$, is properly infinite; so $QT(A_s)\ne\emptyset$ by
\cite[Theorem 1.7]{BRq}. If some $M_m(A)$ were properly infinite, then, $\bigcup_sM_m(A_s)$ being dense in $M_m(A)$, there would be $w_1,w_2$ in some $M_m(A_s)$ with $\|w_j^*w_j-1\|<\frac12$ and $\|w_2^*w_1\|<\frac12$, and
\cite[Lemma 2.4]{BRq} with $p=1$ would make $M_m(A_s)$ properly infinite. So $QT(A)\ne\emptyset$, again by \cite[Theorem 1.7]{BRq}. (Alternatively, $QT(A)=\varprojlim QT(A_s)$ by \cite[Proposition II.4.8]{BH}.)

\emph{No traces.} By \eqref{hyp} a tracial state would give $1\le\delta$.

\emph{Invariance.} Let $\sigma\in QT(A)$ and $a_k\in A_s$ as above. In $A_{s+1}$ we have $\sigma(\Gamma(b))=\sigma(ubu^*)=\sigma(b)$ for $b=a_0,a_1,e$. By
Lemma~\ref{cut}, $|\sigma(a'_{k,l})-\sigma(\Gamma(a'_{k,l}))|\le2/l$, hence $|\sigma(a_k)-\sigma(\Gamma(a_k))|\le4/l$ for all $l$. By density and continuity
$\sigma\circ\Gamma=\sigma$ on $(A_s)_h$ for all $s$, hence on $A_h$.
\end{proof}

\begin{corollary}\label{QB}
There is a real AW$^*$-factor $M$ of type II$_1$ which is not a real W$^*$-algebra; moreover $M+iM$ is an AW$^*$-factor of type II$_1$.
\end{corollary}
\begin{proof}
Let $\sigma$ be an extreme point of $QT(A)$, $I=\{x:\sigma(x^*x)=0\}$. By \cite[Proposition 3.2]{Hq}, $\sigma$ induces a faithful $\bar\sigma\in QT(A/I)$, clearly again
extreme. Let $N$ be the AW$^*$-completion of $(A/I,\bar\sigma)$ \cite[Definition 4.5]{Hq}: the norm bounded $d_{\bar\sigma}$-Cauchy sequences modulo the null sequences. It is a finite
AW$^*$-algebra with a faithful normal quasitrace, and a factor by \cite[Proposition 4.6]{Hq}. By Theorem~\ref{main}, $\sigma\circ\Gamma=\sigma$ on $A_h$ (on all of $A$ one has $\sigma(\Gamma(x))=\overline{\sigma(x)}$). Applied to the elements $x^*x$ and $(x-y)^*(x-y)$ this gives
$\Gamma(I)=I$ and shows that $\Gamma$ is $d_{\bar\sigma}$-isometric. Hence $\Gamma$ extends to a conjugate linear involutive
$*$-automorphism $\bar\Gamma$ of $N$. Let $M=N^{\bar\Gamma}$; then $N=M+iM$. For $S\subseteq M$ the right annihilator of $S$ in $N$ is $pN$ for a unique projection $p$; it is
$\bar\Gamma$-invariant, so $p\in M$ and the right annihilator in $M$ is $pM$. Thus $M$ is a real AW$^*$-algebra (this is \cite[Proposition 4.3.1]{AR}). Its center lies in $Z(N)\cap M=\C1\cap M=\R1$, so $M$ is a real AW$^*$-factor in the sense of \cite[Section 4.2]{AR}. $N$
contains the images of $X_1,\dots,X_8$, so it has no tracial state; hence $N$ is not of type I$_n$, so it is of type II$_1$, and it is not a W$^*$-algebra.
If $M$ were a real W$^*$-algebra, $N=M+iM$ would be a W$^*$-algebra \cite[Section 1.2 and Proposition 4.1.2]{AR}. Finally $M$ is of type II$_1$, because $N$ is \cite[Theorem 4.7.5(iii)]{AR}. Here is a direct argument: $M$ is finite, since $N$ is ($v^*v=1$ in $M$ implies
$vv^*=1$), and it has no nonzero semi-abelian projection, i.e.\ no projection $p\ne0$ such that every projection of $pMp$ is central in $pMp$ (in the real case this is the notion that defines the type; it is
weaker than ``abelian'', as the quaternions show). Indeed, let $p$ be such a projection. A projection of $pMp$ is then central in $pNp=pMp+i\,pMp$, which is a factor, so it is $0$ or $p$. Since $pMp$ contains the spectral
projections of its self-adjoint elements, $(pMp)_h=\R p$. Hence $x^*x=xx^*=\|x\|^2p$ for $x\in pMp$, so $pMp$ is a normed division algebra over $\R$, i.e.\ $\R$, $\C$ or the quaternions, and $pNp$ is finite dimensional.
This is impossible in a II$_1$ factor.
\end{proof}

Claude and ChatGPT (OpenAI) were used to search for errors in the argument. The authors take full responsibility for the content of the paper.

\end{document}